\documentclass[11pt,reqno,oneside]{amsart}
\usepackage[T1]{fontenc}
\usepackage{lmodern,amsmath,amssymb,amscd}
\usepackage[a4paper,textwidth=153mm,textheight=237mm,centering,
            headheight=14pt,headsep=18pt]{geometry}
\usepackage{microtype}
\usepackage[shortlabels]{enumitem}
\usepackage[dvipsnames]{xcolor}
\usepackage[hyphens]{url}
\usepackage[colorlinks=true,linkcolor=MidnightBlue,citecolor=MidnightBlue,
            urlcolor=MidnightBlue,bookmarksnumbered=true]{hyperref}
\usepackage{bookmark}
\hypersetup{pdftitle={Finite morphisms and quotient singularities}}
\setlist[enumerate]{leftmargin=*,itemsep=3pt,topsep=4pt}
\numberwithin{equation}{section}

\newtheorem{theorem}{Theorem}[section]
\newtheorem{conjecture}[theorem]{Conjecture}
\newtheorem{proposition}[theorem]{Proposition}
\newtheorem{lemma}[theorem]{Lemma}
\newtheorem{corollary}[theorem]{Corollary}

\newcommand{\CC}{\mathbb C}
\newcommand{\AAf}{\mathbb A}
\newcommand{\OO}{\mathcal O}
\newcommand{\EE}{\mathcal E}
\newcommand{\m}{\mathfrak m}

\DeclareMathOperator{\Hom}{Hom}
\DeclareMathOperator{\End}{End}
\DeclareMathOperator{\GL}{GL}
\DeclareMathOperator{\Frac}{Frac}
\DeclareMathOperator{\Tr}{Tr}
\DeclareMathOperator{\Spec}{Spec}
\DeclareMathOperator{\Gal}{Gal}
\DeclareMathOperator{\id}{id}
\DeclareMathOperator{\rank}{rank}
\DeclareMathOperator{\htp}{ht}

\title{Finite covers and quotient singularities}
\date{}
\author{Zheng Xu}
\address{Department of Mathematics, Southern University of Science and Technology (SUSTech), 1088 Xueyuan Rd, Nanshan District, Shenzhen, Guangdong, China, 518055}
\email{xuz6@sustech.edu.cn}
\begin{document}
\begin{abstract}
We prove that a normal variety admitting a finite smooth cover has only quotient singularities. In particular, the base of a Lagrangian
fibration from a hyperk\"ahler manifold has only quotient
singularities, recovering a recent result by OpenAI.
\end{abstract}
\maketitle

\section{Introduction}

Recall the following conjecture by Gurjar \cite{Gur03}, see also \cite[\S2.24]{Kol07}.

\begin{conjecture}\label{conj:gurjar}
    Let $f\colon Y\to X$ be a finite smooth cover over a normal complex variety. Then $X$ only has quotient singularities.
\end{conjecture}

It was proved by Brieskorn \cite[Satz~2.8]{Bri68} for surfaces, and open in dimension $\ge 3$. In this note we prove Conjecture \ref{conj:gurjar}.

\begin{theorem}\label{thm:main}
\leavevmode

\noindent (1) Let $f\colon Y\to X$ be a finite cover of normal
varieties of dimension $n$ over an algebraically closed field $k$. Assume that
$Y$ is smooth and $\deg f$ is invertible in $k$. For every closed point $x\in X$ there is a finite subgroup $D\subset\GL_n(k)$ of order invertible
in $k$, acting freely in codimension one, such that $(X,x)$
and $(\AAf_k^n/D,\bar 0)$ have a common \'etale neighborhood.

\noindent (2) Let $f\colon(Y,y)\to(X,x)$ be a finite surjection of
complex analytic germs with $Y$ smooth and $X$ normal of
dimension $n$. Then
$$
                    (X,x)\simeq(\CC^n,0)/D
$$
for a finite subgroup $D\subset\GL_n(\CC)$ acting freely in
codimension one.
\end{theorem}

As a corollary, we have the following result by taking $Y$ to be a horizontal slice in $M$.

\begin{corollary}\label{cor:base}
Let $g\colon M\to X$ be a Lagrangian fibration from a hyperk\"ahler manifold. Then $X$ has only quotient singularities.
\end{corollary}

Corollary \ref{cor:base} also holds for a singular hyperk\"ahler variety $X$ with $b_2(X)\ge 5$ by \cite[Remark 3.6]{Liu26b}.
Together with the result that $X$ can never only admit quotient singularities \cite{Ope26}, Corollary \ref{cor:base} implies the following conjecture. See also \cite{Kim26,Liu26b} for simplification and explaination.

\begin{conjecture}
\label{conj:base-is-Pn}
    Let $M$ be a hyperk\"ahler manifold of dimension $2n$, and let $f\colon M \rightarrow X$ be a projective Lagrangian fibration. Then $X \cong \mathbb{P}^n$.
\end{conjecture}

For previous results on this conjecture, we refer to \cite{HM22,HX22,Ou19,MX26} and references there.

\subsection{Outline of the proof}

We explain how to find $D$ in Theorem~\ref{thm:main}. Both parts
reduce to a finite local extension $R\subset S$ of complete local
$k$-domains with algebraically closed residue field $k$, where
$R$ is normal, $S$ regular and $[\Frac S:\Frac R]$ invertible in
$k$. 

If $\Frac S/\Frac R$ is Galois, then $R$ is the invariant ring
of $S$ under the Galois group. In general, let $B$ be the
normalization of $R$ in the Galois closure $E$ of $\Frac S/\Frac R$.
Let $G=\Gal(E/\Frac R)$ and let $N$ be the subgroup generated
by the inertia groups at the height-one prime ideals of $B$.
As in the proof of \cite[Proposition~3.3]{Ope26}, we take
$T=B^N$. By purity of the branch locus over $S$, we have
$$
                 R\subset T\subset S\subset B,\qquad R=T^D,\qquad D=G/N.
$$
Here $|D|$ divides $[\Frac S:\Frac R]$ and $D$ has trivial inertia
in codimension one. If $S$ is free over $T$, then $T$ is regular
and we can linearize the action of $D$. Hence we can assume that $S$ is not free over $T$.

In Section~\ref{s-free}, we provide a criterion for a finite extension
$T\subset S$ to be free over $T$.
Set $e=[\Frac S:\Frac T]$ and view the normalized trace
$r\colon S\to T$ as an element of $\End_T(S)$. Since $S$ is not free
over $T$, the criterion says that there is  an $S$-linear map
$$
       \Phi\colon\End_T(S)\to S,\qquad \Phi(\id_S-r)=1,
$$
where $S$ acts by multiplication. Note that $r$ is the
average of the $e$ distinct restrictions $\gamma|_S$ for $\gamma\in N$.
These maps agree at the closed point of $\Spec B$.

We explain how to construct $\Phi$. Let $\m_T,\m_S$ be the maximal
ideals of $T,S$. Since $S$ is not free over $T$, we have
$\dim_k S/\m_T S>e$. The endomorphisms $u\in\End_T(S)$ give at
most $e$ independent linear forms on $S/\m_T S$. The inverse image $J$ of their common kernel
strictly contains $\m_T S$ and is preserved by every $u$.
In characteristic $p>0$, set $q=p^j$, $j\geq 1$, and
$I^{[q]}=(b^q\mid b\in I)$ for any ideal $I\subset S$.
Since $S$ is regular, it is free over $S^q$. It follows that
each $u$ preserves $J^{[q]}$.
Take an $S$-linear form $\lambda\colon J\to k$ vanishing on
$\m_T S$ and $a\in J$ such that $\lambda(a)=1$ and $r(a)=0$.
Pulling back $\lambda$ by the $q$th power map gives an
$S$-linear map $\lambda_q\colon J^{[q]}\to S/\m_S^{[q]}$
such that $\lambda_q(b^q)=\lambda(b)^q$ for all $b\in J$.
Since $r(a^q)=0$, we can take
$$
              \Phi_q(u)=\lambda_q(u(a^q))\in  S/\m_S^{[q]}.
$$
Since $\Phi_q(\id_S-r)=1$, the linear equations for $\Phi$ have
solutions to arbitrary order. Krull's intersection theorem gives
a solution in $S$.
In characteristic zero, we can construct it by spreading-out.

Back to the proof.
As $\gamma(S)$ need not lie in $S$, in Section~\ref{s-local}
we extend $\Phi$ to an $E$-linear map $\Phi_E$ on $\Hom_T(S,E)$.
Set $b_\gamma=\Phi_E(\gamma|_S)$. For every height-one prime $P$ of
$B$, the module $S\otimes_T T_{P\cap T}$ is free over $T_{P\cap T}$.
By localization, using a $T_{P\cap T}$-basis $a_1,\ldots,a_e \in S$ of $S\otimes_T T_{P\cap T}$, we can write
$$
          b_\gamma=\sum\nolimits_{i=1}^e c_i\gamma(a_i)
$$
with $c_i\in B_P$ independent of $\gamma$. Hence $b_\gamma\in B_P$
and $b_{\tau\gamma}-b_\gamma\in PB_P$ for every inertia element
$\tau$ at $P$. By normality $b_\gamma\in B$ and $b_{\tau\gamma}-b_\gamma\in P\subset \m_B$, where $\m_B$ is the maximal ideal of $B$. Since the inertia groups generate $N$, all
$b_\gamma$ have the same residue modulo $\m_B$. Taking the average gives
$\Phi(r)\equiv\Phi(\id_S)$ modulo $\m_B$,
a contradiction.
Thus $S$ is free over $T$ and $R\simeq k[[z_1,\ldots,z_n]]^D$.
Theorem~\ref{thm:main} follows by Artin approximation.

\subsection*{Acknowledgements}
I would like to thank Niklas M\"uller, Wenhao Ou, Jakub Witaszek and Chenyang Xu for helpful discussions, and thank Zhiyu Tian and Qizheng Yin for comments. After the first version of this article was uploaded to arXiv, I was informed by Zhiyu Liu that he independently obtained Theorem \ref{thm:main}, using quite different methods \cite{Liu26a}.
The author is supported by start-up and matching funds (Y01286160) from the Southern University of Science and Technology (SUSTech).

\subsection*{AI disclosure} 
This article is a byproduct of my interactive discussions with GPT 6.2 and 6.3 about the applications of free rational curves to singularities. With the help of GPT 6.2 and 6.3, I obtained a short proof of Corollary \ref{cor:base} using free rational curves. I later realized that free rational curves are actually unnecessary, and that the proof can be simplified to yield a stronger Theorem \ref{thm:main}. After having GPT 6.3 Astra generate a proof containing the key ideas, I checked, simplified, and rewrote the proof.

\section{A criterion for freeness}\label{s-free}

In this section, we give a criterion for a finite extension
$T\subset S$ to be free over $T$ (see Proposition~\ref{p-free}).
We let $S$ act on $\End_T(S)$ by $(su)(a)=s\,u(a)$ and denote
by $\m_A$ the maximal ideal of a local ring $A$.

\subsection{Positive characteristic and reduction to positive characteristic}
Let $T\subset S$ be a finite local extension of domains with
the same residue field $k$. In positive characteristic, we use
the closed fiber $S/\m_T S$ to construct $\Phi$ modulo Frobenius
powers of $\m_S$.

Set $e=[\Frac S:\Frac T]$. By Nakayama's lemma,
$\dim_k S/\m_T S\geq e$, with equality if and only if $S$ is
free over $T$. Indeed, the kernel of a surjection $T^{\oplus e}\to S$
is torsion-free of rank zero.

Assume that $T$ is normal and $e$ is invertible in $k$. Then
$r(a)=\Tr_{\Frac S/\Frac T}(a)/e\in T$ for all $a\in S$.
We view the normalized trace $r\colon S\to T$ as an element of
$\End_T(S)$ with $r|_T=\id_T$. In characteristic $p>0$, set
$I^{[q]}=(b^q\mid b\in I)$ for an ideal $I\subset S$ and $q=p^j$.

\begin{lemma}\label{l-frob}
Let $k$ be an algebraically closed field of characteristic $p>0$
and $T\subset S$ a finite local extension of complete Noetherian
local $k$-domains with residue field $k$. Assume that $T$ is
normal, $S$ is regular and $e=[\Frac S:\Frac T]$ is prime to $p$.
Let $r\colon S\to T$ be the normalized trace. If $S$ is not
free over $T$, then for every $q=p^j$, $j\geq1$, there is an
$S$-linear map
$$ \Phi_q\colon\End_T(S)\to S/\m_S^{[q]}  \quad\text{such that}\quad \Phi_q(\id_S-r)=1.
$$
\end{lemma}

\begin{proof}
Set $K=\Frac T$, $L=\Frac S$ and $\EE=\End_T(S)$. Each $u\in\EE$
induces a linear form
$$ \bar u\colon S/\m_T S\to k,\qquad    \bar b\mapsto u(b)\bmod\m_S.
$$
If $\bar u_1,\ldots,\bar u_l$ are linearly independent, we can
take $b_1,\ldots,b_l\in S$ such that $\det(u_i(b_j))$ is a unit
in $S$. Thus $u_1,\ldots,u_l$ are linearly independent over $L$
in $\End_K(L)$ and $l\leq\dim_L\End_K(L)=e$.

Since $S$ is not free over $T$, we have $\dim_k S/\m_T S>e$.
Thus the $\bar u$ have a nonzero common kernel. Its inverse image
in $S$ is
$$ J=\{b\in S\mid u(b)\in\m_S\text{ for all }u\in\EE\}.
$$
Since $v\circ u\in\EE$ for all $u,v\in\EE$, we have $u(J)\subset J$.
In particular, $J$ is an ideal since $\EE$ contains all
multiplication maps.

By Nakayama's lemma, the nonzero $S$-module $J/\m_T S$ admits
a quotient isomorphic to $k$. Take an $S$-linear map
$\lambda\colon J\to k$ vanishing on $\m_T S$ and $a\in J$ with
$\lambda(a)=1$. Since $r(a)\in\m_S\cap T=\m_T$, we can replace
$a$ by $a-r(a)$ and assume that $r(a)=0$. Thus
$u\mapsto\lambda(u(a))$ sends $\id_S-r$ to $1\in k$.

As $S$ is regular, we can write $S=k[[x_1,\ldots,x_n]]$ with
$n=\dim S$ \cite[Tag~0C0S]{Sta26}. Since $k$ is perfect, the
monomials $x^\alpha$ with $0\leq\alpha_i<q$ form a basis of
$S$ over $S^q$. In particular, the $q$th power map $F^j\colon
S\to S$ is flat. Thus $J\otimes_{S,F^j}S$ is identified with
$J^{[q]}$ via $b\otimes s\mapsto sb^q$. Pulling back $\lambda$
by $F^j$ gives an $S$-linear map
$$ \lambda_q\colon J^{[q]}\to S/\m_S^{[q]},\qquad  \lambda_q(b^q)=\lambda(b)^q\quad(b\in J).
$$

We claim that $u(J^{[q]})\subset J^{[q]}$ for every $u\in\EE$.
Fix $s\in S$ and write
$u(sb^q)=\sum\nolimits_\alpha u_\alpha(b)^q x^\alpha.$
By uniqueness, each $u_\alpha\colon S\to S$ is additive.
For $t\in T$, the equality $u(s(tb)^q)=t^qu(sb^q)$ gives
$u_\alpha(tb)=t u_\alpha(b)$. Hence $u_\alpha\in\EE$ and
$u_\alpha(J)\subset J$. Thus $u(sb^q)\in J^{[q]}$ for $b\in J$.

Set $\Phi_q(u)=\lambda_q(u(a^q))$. By the claim, $\Phi_q$ is
well defined and $S$-linear. Since $e^q=e$ in $k$, the trace
formula gives $r(a^q)=r(a)^q=0$. Hence
$\Phi_q(\id_S-r)=\lambda_q(a^q)=1$.
\end{proof}

In characteristic zero, we use Artin approximation to spread out
finitely many power series in $t=(t_1,\ldots,t_n)$. 

\begin{lemma}\label{l-specialize}(\cite[Corollary~2.1]{Art69})
Let $k$ be a field of characteristic zero, $t=(t_1,\ldots,t_n)$
and $A_0\subset k[[t]]$ a finitely generated $\mathbb Z[t]$-subalgebra.
For every integer $c>0$ there exist a finitely generated
$\mathbb Z$-subalgebra $\Lambda\subset k$ and a $\mathbb Z[t]$-algebra
homomorphism
$$   \alpha\colon A_0\to\Lambda[[t]],\qquad
      \alpha(a)\equiv a\ \ \mathrm{mod}\ (t)^c$$
for all $a\in A_0$.
\end{lemma}

\subsection{The freeness criterion}
We construct $\Phi$ from a presentation of $\End_T(S)$ over $S$.

\begin{proposition}\label{p-free}
Let $k$ be an algebraically closed field and $T\subset S$ a finite
local extension of complete Noetherian local $k$-domains with
residue field $k$. Assume that $T$ is normal, $S$ is regular and
$e=[\Frac S:\Frac T]$ is invertible in $k$. Let $r\colon S\to T$
be the normalized trace. If $S$ is not free over $T$, then there
exists an $S$-linear map
$$ \Phi\colon\End_T(S)\to S           \quad\text{such that}\quad\Phi(\id_S-r)=1.
$$
\end{proposition}

\begin{proof}
Take generators $\id_S-r,u_1,\ldots,u_l$ of $\End_T(S)$ over $S$
and write a finite set of defining relations as
\begin{equation}\label{e-system}
       \sum\nolimits_{i=1}^l c_{ji}u_i=\eta_j(\id_S-r)
                         \qquad(1\leq j\leq h).
\end{equation}
Then $\Phi(\id_S-r)=1$ and $\Phi(u_i)=\xi_i$ define an $S$-linear
map if and only if $C\xi=\eta$, where $C=(c_{ji})$ and
$\eta=(\eta_j)$.

In characteristic $p>0$, applying $\Phi_q$ of Lemma~\ref{l-frob}
to \eqref{e-system} gives a solution modulo $\m_S^{[q]}$ for
arbitrarily large $q$. Thus $\eta\in CS^{\oplus l}$ by Krull's intersection
theorem applied to $S^{\oplus h}/CS^{\oplus l}$.

Assume that $\operatorname{char}k=0$ and that $C\xi=\eta$ has no
solution. Take a system of parameters $t=(t_1,\ldots,t_n)$ of $T$.
By Krull's intersection theorem again, the system has no solution
modulo $(t)^c$ for some $c\geq 2$.
To specialize \eqref{e-system} to positive characteristic, set
$A=k[[t]]$. By Noether normalization and miracle flatness
\cite[Tags~032D and~00R4]{Sta26}, $S$ and its direct summand $T$
are finite free over $A$. Using an $A$-basis of $S$ extending
one of $T$, we apply Lemma~\ref{l-specialize} to the structure
constants of $S$ and the coefficients of $r,u_i,C,\eta$.
This spreads out $T\subset S$, the $T$-linear retraction $r$ and
the $T$-linear endomorphisms $u_i$ satisfying \eqref{e-system}
over $\Lambda[[t]]$ without changing the coefficients modulo $(t)^c$.
The trace identity
\begin{equation}\label{e-trace}
       \Tr_{S/A}(ab)=e\,\Tr_{T/A}(r(a)b)\qquad(a\in S,\ b\in T)
\end{equation}
is also preserved since both traces are computed from multiplication
matrices.

Denote reduction modulo $(t)^c$ by a bar. Since $c\geq 2$, we have
$$\dim_k\m_{\bar S}/\m_{\bar S}^2=n,\qquad
       \dim_k\bar S/\m_{\bar T}\bar S>e,\qquad
       \bar\eta\notin\bar C\bar S^{\oplus l}.
$$
After enlarging $\Lambda$, the residue maps of $\bar T$ and
$\bar S$ are defined over $\Lambda$. They split via the unit
maps, so their nilpotent kernels commute with base change.
Thus both rings remain local under specialization.
After localizing $\Lambda$, we may assume that all three
conditions are preserved under specialization, since they are
rank conditions on matrices over $\Lambda$.
Set $m=\rank_A T$ and specialize to an algebraically closed field
$k'$ of characteristic $p\nmid me$. Set $A'=k'[[t]]$. We obtain complete local rings
$T'\subset S'$ finite free over $A'$ of ranks $m$ and $me$.
By the first two conditions, $S'$ is regular and is not free
over $T'$ since $[\Frac S':\Frac T']=e$.
As $r'$ is a $T'$-linear retraction, $T'=S'\cap\Frac T'$ is normal.
Since $p\nmid m$, the trace pairing of $\Frac T'/\Frac A'$ is
nondegenerate. Hence \eqref{e-trace} identifies $r'$ with the
normalized trace.

By the positive characteristic case, there is an $S'$-linear map
$\Phi'\colon\End_{T'}(S')\to S'$ with $\Phi'(\id_{S'}-r')=1$.
Applying $\Phi'$ to the specializations of \eqref{e-system} gives
a solution $\xi'_i=\Phi'(u'_i)$ of $C'\xi'=\eta'$, contrary to
the third condition.
\end{proof}

\section{Proof}\label{s-local}

In this section, we prove Theorem~\ref{thm:main}. We first
construct the group $D$ for a finite extension of complete
local rings.

\begin{proposition}\label{p-local}
Let $k$ be an algebraically closed field and $R\subset S$ a finite
local extension of complete Noetherian local $k$-domains with
residue field $k$. Assume that $R$ is normal of dimension $n$,
$S$ is regular and $d=[\Frac S:\Frac R]$ is invertible in $k$.
Then there is a finite subgroup $D\subset\GL_n(k)$ of order
dividing $d$, acting freely in codimension one, such that
$$ R\simeq k[[z_1,\ldots,z_n]]^D.
$$
\end{proposition}

\begin{proof}
We can assume that $n>0$, as otherwise $R=S=k$. Since $d$ is
invertible in $k$, $\Frac S/\Frac R$ is separable. Let $E$ be its
Galois closure and $B$ the normalization of $R$ in $E$. Then $B$
is finite over $R$ by separability and local since $R$ is henselian
and $B$ is a domain \cite[Tags~032L and~04GG]{Sta26}. Set
$G=\Gal(E/\Frac R)$ and $H=\Gal(E/\Frac S)$. By normality,
$R=B^G$ and $S=B^H$.

\smallskip
\noindent\textbf{Step 1.} In this step, we construct an intermediate
ring $R\subset T\subset S$ such that $\Frac T/\Frac R$ is Galois
with trivial inertia in codimension one. For every height-one
prime $P$ of $B$, the inertia group at $P$ is
$$ I_P=\{\tau\in G\mid\tau(b)-b\in P\text{ for all }b\in B\}.
$$

Let $N$ be the subgroup generated by the $I_P$. Since
$\gamma I_P\gamma^{-1}=I_{\gamma P}$ for $\gamma\in G$, $N$ is
normal in $G$. Set $T=B^N$ and $D=G/N$. Then $T$ is the
normalization of $R$ in $E^N$ and $R=T^D$. By \cite[Tag~0BSX]{Sta26}, the inertia
group of $D$ at $P\cap T$ is the image of $I_P$ in $D$, hence
is trivial. By lying over, going down and incomparability,
the height-one primes of $T$ are precisely the $P\cap T$ with
$\htp P=1$.

To prove that $T\subset S$, it suffices to show that $H\subset N$.
For $S=B^H\subset B^{H\cap N}$, the inertia group at $P\cap B^{H\cap N}$
is the image of $H\cap I_P$ in $H/(H\cap N)$, hence is trivial.
Thus $B^{H\cap N}$ is \'etale over $S$ in codimension one
\cite[Tag~0BST]{Sta26}.

Since $S$ is regular and $B^{H\cap N}$ is normal of the same
dimension, the extension is finite \'etale by purity of the
branch locus \cite[Tag~0BMB]{Sta26}. As $S$ is strictly henselian
and $B^{H\cap N}$ is a domain, $B^{H\cap N}=S$.
Hence $H\subset N$ and
$$  R\subset T\subset S\subset B,\qquad d=[G:H]=|D|\,[N:H].
$$

\smallskip
\noindent\textbf{Step 2.} In this step, we prove that $S$ is free
over $T$. Set $K=\Frac T$, $L=\Frac S$ and $e=[L:K]=[N:H]$.
Let $r\colon S\to T$ be the normalized trace. As $T$ is finite
and local over $R$, it is complete with residue field $k$.

Assume that $S$ is not free over $T$. Since $e$ divides $d$,
Proposition~\ref{p-free} gives an $S$-linear map
$$\Phi\colon\End_T(S)\to S,\qquad \Phi(\id_S-r)=1.
$$

Take representatives $\gamma_1=1,\ldots,\gamma_e$ of the cosets
$\gamma H$ in $N$. Their restrictions to $L$ are precisely the
$K$-embeddings of $L$ into $E$. Hence $r$ is the average of the
$\gamma_i|_S$. As $\gamma(S)$ need not lie in $S$ for $\gamma\in N$,
we extend $\Phi$ to an $E$-linear map $\Phi_E\colon\Hom_T(S,E)\to E$ via
$$\End_T(S)\otimes_S E\simeq\End_K(L)\otimes_L E\simeq\Hom_K(L,E)\simeq\Hom_T(S,E).
$$

For $\gamma\in N$, set $b_\gamma=\Phi_E(\gamma|_S)$. We claim
that $b_\gamma\in B$ and
\begin{equation}\label{e-inertia}
                  b_{\tau\gamma}-b_\gamma\in P\qquad(\tau\in I_P)
\end{equation}
for every height-one prime $P$ of $B$.

Set $\mathfrak p=P\cap T$. The finite torsion-free module
$S_{\mathfrak p}=S\otimes_T T_{\mathfrak p}$ is free over the
discrete valuation ring $T_{\mathfrak p}$. Clearing denominators,
we can take a basis $a_1,\ldots,a_e$ with $a_i\in S$.
Let $v_1,\ldots,v_e$ be the dual basis, viewed as endomorphisms
of $S_{\mathfrak p}$ via $T_{\mathfrak p}\subset S_{\mathfrak p}$.

By localization, $\Phi$ induces a map $\Phi_{\mathfrak p}\colon
\End_{T_{\mathfrak p}}(S_{\mathfrak p})\to S_{\mathfrak p}$.
Since $\gamma$ fixes $T_{\mathfrak p}$, we have
$$ \gamma|_S=\sum\nolimits_{i=1}^e\gamma(a_i)v_i|_S,\qquad b_\gamma=\sum\nolimits_{i=1}^e c_i\gamma(a_i),
$$
where $c_i=\Phi_{\mathfrak p}(v_i)\in S_{\mathfrak p}\subset B_P$
are independent of $\gamma$. Thus $b_\gamma\in B_P$ and
$$ b_{\tau\gamma}-b_\gamma
       =\sum\nolimits_{i=1}^e c_i\bigl(\tau(\gamma(a_i))-\gamma(a_i)\bigr)
       \in PB_P
$$
for $\tau\in I_P$. By normality, $B$ is the intersection of all
these $B_P$ in $E$ \cite[Tag~0AVB]{Sta26}. Hence $b_\gamma\in B$
and $b_{\tau\gamma}-b_\gamma\in PB_P\cap B=P$.

Since the $I_P$ generate $N$ and $P\subset\m_B$, it follows from
\eqref{e-inertia} that all $b_\gamma$ have the same residue
modulo $\m_B$. Applying $\Phi_E$ to the trace formula gives
the contradiction
$$1=\Phi(\id_S-r)=b_1-\frac{1}{e}\sum\nolimits_{i=1}^e b_{\gamma_i}\in\m_B.
$$

\smallskip
\noindent\textbf{Step 3.} In this step, we linearize the action of
$D$ on $T$. By Step~2, $S$ is faithfully flat over $T$. Hence
$T$ is regular \cite[Tag~07NG]{Sta26}. Since $|D|$ divides $d$,
averaging a $k$-linear section of $\m_T\to\m_T/\m_T^2$ gives a
$D$-equivariant section. Taking a basis $z_1,\ldots,z_n$ of its
image, we have $T=k[[z_1,\ldots,z_n]]$ by \cite[Tag~0C0S]{Sta26},
with $D$ acting linearly.

The induced action on the tangent space is faithful since $D$
acts faithfully on $\Frac T=E^N$. If an element of $D$ fixes a
hyperplane pointwise, it acts trivially modulo the height-one
prime of $T$ generated by the equation of the hyperplane.
By Step~1, this element is the identity. Thus $D$ acts freely
in codimension one and $R=T^D=k[[z_1,\ldots,z_n]]^D$.
\end{proof}

\begin{proof}[Proof of Theorem~\ref{thm:main}]
In (1), fix a closed point $x\in X$ and set $C=(f_*\OO_Y)_x$.
In (2), set $k=\CC$ and $C=\OO_{Y,y}$. In both cases, we have
a finite extension of domains $A=\OO_{X,x}\subset C$ with $A$
normal and $d=[\Frac C:\Frac A]$ invertible in $k$.

Set $R=\widehat A$. Since the radical of $\m_A C$ is the
intersection of the maximal ideals of $C$, the Chinese remainder
theorem gives
$$  C\otimes_A R\simeq\prod\nolimits_{y\in f^{-1}(x)} \widehat{\OO}_{Y,y}
$$
with only one factor in (2). Each factor is regular.

Let $\rho\colon C\otimes_A R\to R$ be the extension of the
normalized trace $C\to A$. Since the idempotents of the factors
sum to $1$ and $\rho(1)=1$, we can take one of them, say $u$,
such that $\rho(u)$ is a unit. Set $S=u(C\otimes_A R)$.
Then $R\to S$, $a\mapsto au$, admits the $R$-linear retraction
$s\mapsto\rho(s)/\rho(u)$. Hence $R$ is a domain and
$R=S\cap\Frac R$ inside $\Frac S$. In particular, $R$ is normal.

Set $K=\Frac R$. On $C\otimes_A K=\Frac C\otimes_{\Frac A}K$,
multiplication by $u$ is the projection onto $S\otimes_R K=\Frac S$.
Computing its trace by base change gives
$$ [\Frac S:K]\cdot 1_K=d\,\rho(u)\ne 0.
$$

Let $D$ be the group given by Proposition~\ref{p-local} for
$R\subset S$. Take $U=\AAf_k^n$ in (1) and $U=\CC^n$ in (2).
The quotient map $U\to U/D$ is finite, $0$ is the only point
over its image $\bar 0$ and $\OO_{U/D,\bar 0}=\OO_{U,0}^D$.
In (2), this follows from Cartan's theorem \cite[Satz~2.1]{Bri68}.

Since $|D|$ is invertible in $k$, completing the averaging
projection $\OO_{U,0}\to\OO_{U,0}^D$ gives
$$\widehat{\OO}_{X,x}\simeq k[[z_1,\ldots,z_n]]^D                         \simeq\widehat{\OO}_{U/D,\bar 0}.
$$
By Artin approximation, $(X,x)$ and $(U/D,\bar 0)$ have a common
\'etale neighborhood in (1) \cite[Corollary~2.6]{Art69} and are
isomorphic as analytic germs in (2) \cite[Corollary~1.6]{Art68}.
\end{proof}

\bibliographystyle{amsalpha}
\bibliography{references}
\ifdefined\pdfglyphtounicode
  \pdfglyphtounicode{parenleftbig}{0028}
  \pdfglyphtounicode{parenrightbig}{0029}
  \pdfglyphtounicode{summationdisplay}{2211}
  \pdfglyphtounicode{summationtext}{2211}
  \pdfglyphtounicode{productdisplay}{220F}
  \pdfglyphtounicode{hatwide}{005E}
\fi
\end{document}